\documentclass[11pt]{article}
\usepackage[T1]{fontenc}
\usepackage[utf8]{inputenc}
\usepackage{lmodern}
\usepackage[margin=1in]{geometry}
\usepackage{amsmath,amssymb,amsthm,mathtools,booktabs,array}
\usepackage[hidelinks]{hyperref}
\usepackage{accsupp}
\newcommand{\copyas}[2]{\BeginAccSupp{method=hex,unicode,ActualText={#1}}#2\EndAccSupp{}}
\hypersetup{pdftitle={The vertex of the Jacobian scheme of a weighted matching cubic},pdfauthor={Sasha Lempers}}
\newtheorem{theorem}{Theorem}[section]
\newtheorem{proposition}[theorem]{Proposition}

\theoremstyle{remark}

\newcommand{\CC}{\mathbb C}
\newcommand{\QQ}{\mathbb Q}
\newcommand{\PP}{\mathbb P}

\newcommand{\pkg}[1]{\path{#1}}
\title{The vertex of the Jacobian scheme of a weighted matching cubic}
\author{Sasha Lempers\\[-0.2em]{\normalsize Independent researcher}}
\date{December 2026}
\begin{document}
\maketitle
\begin{abstract}
We classify the Jacobian schemes of nonzero weighted \(3\times3\) matching cubics over \(\CC\). Every incomplete support has a radical Jacobian ideal, as does the full-support determinant. For all other full-support cubics, adjoining one cubic gives the radical: its quotient by the Jacobian ideal is one-dimensional in degree three, supported at the vertex. We describe the projective components for every support. When one parity is fully supported and the cubic is not a rescaled determinant, general \(\PP^6\) sections are nodal, with dual degrees \(42,44,46,48\) in their respective dual spaces.
\end{abstract}

\section*{Introduction}
The \(3\times3\) determinant and permanent are built from the same six monomials, one for each permutation. The determinant attaches a sign to each monomial; the permanent gives them all coefficient one. We allow the six coefficients to vary. In the normalized family \(G_q\) defined in Section~1, \(q=1\) gives the permanent, while \(q=-1\) gives the determinant after changing the signs of two variables.

One reason to study the singularities of these cubics comes from determinantal complexity. For a homogeneous polynomial \(F\) of degree greater than two, Alper, Bogart and Velasco show that if the singular locus of \(V(F)\) has codimension \(c\ge5\) in the ambient affine space, then a determinant of affine-linear forms representing \(F\) has size at least \(c+1\) \cite[Thm.~1.2]{ABV}. This bound uses only the codimension. The ideal generated by the partial derivatives records more information: it defines the singular scheme, including any nonreduced structure.

The five-term cubic \(G_0\) and the permanent \(G_1\) illustrate the difference. Their affine singular loci both have codimension six, and both cubics have exact determinantal complexity seven (Section~5). Yet the Jacobian ideal of \(G_0\) is radical, while for \(G_1\) the radical modulo the Jacobian ideal is one-dimensional in degree three. Every coordinate annihilates this class, so it is supported at the origin and disappears in projective space. The permanent case was known \cite{ES,LS}. Here we determine exactly which coefficient supports and weights produce this defect, describe the projective singular components, and compute the dual degrees of general sections in the cases covered by Theorem~\ref{surfaces}. The complexity statements concern exact representations, not limits of determinants.

\section{The vertex and the matching grid}
In the physical matrix \(x=(x_{ij})\), put \(m_\sigma=\prod_i x_{i,\sigma(i)}\). Let \copyas{00470020003D002000730075006D005F0028007300690067006D006100200069006E00200053005F003300290020006C0061006D006200640061005F007300690067006D00610020006D005F007300690067006D0061002C0020006E006F006E007A00650072006F}{\(G=\sum_{\sigma\in S_3}\lambda_\sigma m_\sigma\ne0\)} over \(\CC\), and let \(I_G\) be the ideal of its nine partial derivatives (written \(I\) when the cubic is fixed). A matching is active if \(\lambda_\sigma\ne0\). Denote by \(U,V\) the products of the even and odd coefficients, respectively, and by \(\mathfrak m\) the ideal of the nine variables.

\begin{theorem}[The affine classification]\label{main}
If any matching is inactive, or if \(U+V=0\), then \(I_G\) is radical. Otherwise, for any matching monomial \(Q\), the radical is \(I_G+(Q)\) and \(\sqrt{I_G}/I_G\simeq (S/\mathfrak m)(-3)\), where \(S=\CC[x_{ij}]\). The projective Jacobian scheme is reduced in every case.
\end{theorem}

Euler's identity puts \(G\) in \(I_G\). The affine and projective singular schemes are \(\operatorname{Spec}(S/I_G)\) and \(\operatorname{Proj}(S/I_G)\). Section~\ref{supports} lists the components, Section~\ref{vertex} proves the assertion at the vertex, and Section~4 computes the dual degrees for a complete parity. Section~5 separates equivalence at full support from exact determinantal size for any support.

\paragraph{One convention for the grid.}
An even and an odd permutation share exactly one physical cell. Put that cell at their intersection in the matching grid. Its row and column products, not those of the physical matrix, are the six matchings.
\[
\begin{array}{c|ccc}
 &132&213&321\\ \hline
123&a=x_{11}&b=x_{33}&c=x_{22}\\
231&d=x_{23}&e=x_{12}&f=x_{31}\\
312&g=x_{32}&h=x_{21}&i=x_{13}
\end{array}
\]
A grid row or column is a transversal of the physical matrix. We use \(x_{ij}\) for physical indices and \(a,\ldots,i\) for grid positions in row-major order. If a normal form calls for permuting or transposing the grid, these letters denote positions in that chosen grid; the physical indices are not renamed.
\paragraph{Normalizing the coefficients.}
Multiplying each variable by a nonzero scalar scales its matching row and column terms. Six prescribed nonzero multipliers on those terms are possible precisely when the product on the rows equals the product on the columns. To see sufficiency, set the upper left four scalars to one. The first two row and column multipliers specify four more scalars; the two recipes for the last corner then agree.

Suppose all three terms of one parity are active. For incomplete support we may call this parity the rows, exchanging the sides if necessary. A missing term leaves its multiplier free, so all active coefficients can be scaled to one.

When both parities are incomplete, one can also normalize them separately: scale one cell in an inactive column for each active grid row, and one cell in an inactive row for each active grid column. Each chosen cell affects only its own active term.

With the even matchings as rows and \(U\ne0\), set \(q=V/U\). At full support, \(q\ne0\) and the normalized form is
\[
 G_q=abc+def+ghi+adg+beh+q\,cfi .
\]
At \(q=-1\), negating \(g,h\) preserves the row terms and makes all three column coefficients negative. In the rescaled physical coordinates the nine partials are signed minors of the determinant. They generate the prime ideal of the Segre \(\PP^2\times\PP^2\), of projective dimension four. At \(q=0\), write \(G^{(5)}:=G_0\) for the five-term form.

\paragraph{The sixth term at the vertex.}
In the displayed grid, take \copyas{00510020003D00200067006800690020003D00200078005F0031003300200078005F0032003100200078005F00330032}{\(Q=ghi=x_{13}x_{21}x_{32}\)}. The identity
\[
 x_{13}\partial_{13}G_q=Q+q\,x_{13}x_{22}x_{31}
\]
puts \(Q\) in the five-term ideal at \(q=0\). For \copyas{00710020006E006F007400200069006E0020007B0030002C0020002D0031007D}{\(q\notin\{0,-1\}\)} its class is nonzero, but every variable kills it. Projectivization discards this class.
\begin{theorem}[Surfaces and duals with a complete parity]\label{surfaces}
Work in \(S=\CC[x_{ij}]\), with Jacobian ideal \(I=(\partial_{ij}G)\) and vertex ideal \(\mathfrak m=(x_{ij})\). Write \(V(G)\subset\PP^8\) for the projective cubic and \(Y^\vee\) for the closure of the tangent hyperplanes to the smooth locus of \(Y\) in its indicated ambient space. Suppose all three terms of one parity are active. Let \(k\) count the active terms of the opposite parity; for \(k=3\) assume \(q\ne-1\). The projective Jacobian scheme is reduced in these four cases. Its components are the listed planes and smooth quadric surfaces. A general \(T\simeq\PP^6\) in \(\PP^8\) gives a section \(Y=V(G)\cap T\) whose singularities consist exactly of the indicated number of ordinary double points.
\[
\begin{array}{crrrr}
\toprule
 k & \text{planes} & \text{quadric surfaces} & \text{nodes of }Y & \text{dual degree in }T^\vee\\
\midrule
0&27&0&27&42\\1&20&3&26&44\\2&13&6&25&46\\
3\ (q\ne-1)&6&9&24&48\\\bottomrule
\end{array}
\]
\end{theorem}
\paragraph{Relation to earlier results.}
For the ordinary permanent (\(q=1\)), \(\partial_{ij}\operatorname{per}(x)\) is the \(2\times2\) permanent obtained by deleting physical row \(i\) and column \(j\). Eisenbud and Sturmfels already exhibited a cubic witness of nonradicality in this case \cite[Ex.~3.5]{ES}. Thus its Jacobian ideal is the ideal \(P_2(x)\) of Laubenbacher and Swanson. Their Theorem~5.4 identifies the radical, and Theorem~3.3 gives the quotient of length one, generated in degree three when \(x\) is \(3\times3\). Theorems~4.1 and~5.7 give the minimal primes and the primary decomposition, respectively \cite[arXiv version, Thms.~3.3, 4.1, 5.4 and 5.7]{LS}. Their introduction also credits Niermann's independent radical calculations in characteristic zero \cite{LS,Niermann}.

Gruson and Sam give a Pfaffian locus with nine quadric surfaces, along with six linear loci \cite[arXiv version, \S4.2, (3.9)--(3.10), (4.10)]{GS}. We use this description at the level of ideal sheaves on \(\PP^8\): sheafification commutes with the finite intersection. Equivalently, one can take the homogeneous saturation of the intersection. This does not identify the unsaturated ideal generated by the nine partials; we compute the difference at the vertex below. In their Family~3, \(c_1,c_2\) parametrize the alternating form \(c_1h_1+c_2h_2\), with \(h_1,h_2\) fixed. The resulting cubic has coefficients \(-c_1c_2^3\) and \(c_2c_1^3\) on the matching rows and columns, respectively. Up to inversion, their parity-product ratio is \(-(c_1/c_2)^6\). Their condition (4.10) thus covers every nonexceptional full-support parameter over \(\CC\). We compare the three incomplete supports with one complete parity to this family and compute the affine defect uniformly in \(q\). Over \(\CC\), the radical of a binomial ideal is binomial \cite[Thm.~3.1 in the published version]{ES}. Here the issue is whether taking the radical adds a generator, and in which degree. The section degrees follow from the components and the classical correction for a node.

\section{The projective components}\label{supports}
\paragraph{One parity complete, the opposite one incomplete.}
Take all three grid rows active and the first \(k\le2\) grid columns active, normalized to coefficient one. The derivatives in the third grid column give \(ab=de=gh=0\). Thus a grid row has at most two nonzero entries.

Suppose a row has two entries. Its missing position must lie in an active column: the derivative there has a nonzero row product, which must be cancelled by the column product. This forces both other entries of that column to be nonzero. Two double rows cannot miss the same column. If they miss different columns, the third row fills both and misses a third column, which would also have to be active. There are at most two active columns. Hence a double row is unique. Outside that row only the two forced entries occur: any additional entry would create a second double row. The derivative at the gap says that the two products sum to zero. In these four coordinates this is a smooth quadric in \(\PP^3\), one for each of the \(3k\) choices of row and active column.

If no row is double, an active column cannot contain two nonzero entries: the derivative in its third row would force two other entries in that row. Complete any empty rows using the inactive column. A maximal support now chooses one of three entries per row and repeats no active column. Of the 27 choices, seven repeat a specified column (six use it twice, one three times). These exclusions are disjoint. This gives \(27-7k\) planes. Each plane and each quadric satisfies every derivative. Their generic supports distinguish them, and all are surfaces, proving that the list is irredundant and exhaustive.

\paragraph{Full support with \texorpdfstring{\(q\ne-1\)}{q not equal to -1}: return to the physical matrix.}
The derivative in one physical cell is a binomial on its complementary \(2\times2\) rectangle. At a singular point, if two opposite corners are nonzero, the other product must be nonzero too. If an occupied physical row and column met at a zero cell, choose a nonzero cell from each: they are opposite corners, so the intersection cannot be zero. Thus the support is a filled rectangle. If two physical rows are full, multiply the three derivative relations in the remaining row, writing each even term as minus the odd term. On each side the product contains each of the six nonzero cell factors once. Cancelling them gives \(U=-V\). The same argument excludes two full columns. Thus the support is in a physical row, a physical column, or a \(2\times2\) rectangle. On each such rectangle the only remaining equation is a binomial of rank four. These are the six planes and nine smooth quadric surfaces of \cite[\S4.2]{GS}.

\paragraph{Both parities incomplete.}
Let \((r,k)\) record the numbers of active grid rows and columns. Up to transposition, \(1\le r\le2\) and \(0\le k\le r\). Use the first \(r\) rows and \(k\) columns. A support word below sets every other coordinate to zero; without listed equations it denotes the full coordinate space. All quadrics in the table have rank four; the determinantal components are cones over \(\PP^1\times\PP^2\), with vertex the point of coordinate \(i\).
\begin{center}\small
\begin{tabular}{cll}
\toprule
\((r,k)\)& linear components & other components: support, equations \\
\midrule
\((1,0)\)& \(3\) spaces \(\PP^6\): \(xdefghi,\ x\in\{a,b,c\}\)& none\\
\((1,1)\)& \(\PP^4\): \(aefhi\)& \(bcdefghi\): \(bc+dg=0\) (dim.~6)\\
\((2,0)\)& \(9\) spaces \(\PP^4\): \(xyghi,\ x\in\{a,b,c\},\, y\in\{d,e,f\}\)& none\\
\((2,1)\)& \(4\) spaces \(\PP^4\): \(xyghi,\ x\in\{b,c\},\, y\in\{e,f\}\)& \(bcdghi\): \(bc+dg=0\) (dim.~4)\\
&& \(aefghi\): \(ag+ef=0\) (dim.~4)\\
\((2,2)\)& \(\PP^4\): \(cfghi\)& \(bcdfghi\): minors of \(M_1\) (dim.~4)\\
&& \(acefghi\): minors of \(M_2\) (dim.~4)\\
\bottomrule
\end{tabular}
\end{center}
The listed minors are all \(2\times2\) minors, with
\[
 M_1=\begin{pmatrix}b&g&f\\-d&c&h\end{pmatrix},
 \qquad M_2=\begin{pmatrix}a&h&f\\-e&c&g\end{pmatrix}.
\]
Each listed ideal is prime: coordinate ideals are prime, a rank-four quadric is irreducible, and the minors here generate the prime ideal of a generic rank-at-most-one matrix variety. In the last two components \(i\) is a free coordinate.

For \(k=0\), the derivatives allow at most one nonzero entry per active grid row. For \((1,1)\), split according to whether \(a=0\) in the equations \(ab=ac=ad=ag=bc+dg=0\). For \((2,1)\), the cases \(a\ne0\) and \(d\ne0\) give the two quadrics by closure; if \(a=d=0\), the remaining equations are \(bc=ef=0\). For \((2,2)\), the monomials \(ab,ad,be,de\) force \(a=e=0\) or \(b=d=0\). In the first branch \(bc+dg=bh+df=0\); when \((b,d)\ne(0,0)\), these force \(cf-gh=0\), giving the minors of \(M_1\). In the second branch use \(ac+eh=ag+ef=0\) and \((a,e)\ne(0,0)\) to obtain the minors of \(M_2\). If both pairs vanish the full \(cfghi\) space occurs, including points where \(cf-gh\ne0\). This last linear component would be missed by listing only maximal supports. The other entries are irredundant by their generic supports. Appendix~\ref{finite} also verifies the prime intersections as ideal equalities by exact elimination.

\section{The class at the vertex}\label{vertex}
There are two issues: identifying a class that survives the derivatives, and proving that it accounts for the entire difference from the radical. We first handle the class itself at full support with \(q\ne-1\).

\paragraph{The nonzero class of \(Q\).}
Grade each \emph{physical} variable \(x_{ij}\) by its row and its column: it contributes one to each of the corresponding two margins. The multidegree with all six margins one contains exactly the six matching monomials. In that degree the only multiples of the generators of \(I\) are \(x_{ij}\partial_{ij}G_q\) and their linear combinations: no other variable restores the two missing margins. In the basis of weighted terms these are the edge sums of the matching grid, regarded as a bipartite graph \(K_{3,3}\). They span a hyperplane: a functional annihilating them takes one value on all row terms and its negative on all column terms. Taking that value to be one shows \copyas{00510020006E006F007400200069006E00200049}{\(Q\notin I\)}. In the quotient all three weighted row terms coincide.

\paragraph{Why every coordinate kills \(Q\).}
Three corners of a rectangle in the matching grid give a cubic monomial. For one of these monomials the derivative relations in \(S/I\) give
\[
             egh=-acg=cef=-q^{-1}egh .
\]
Since \copyas{00710020006E006F007400200069006E0020007B0030002C0020002D0031007D}{\(q\notin\{0,-1\}\)}, this monomial vanishes. The same holds for every triple of corners. Indeed any permutation of the matching rows and columns preserves the ratio of coefficient products. The margin construction of Section~1 restores the original coefficients by diagonal scaling. The composite of the grid permutation and diagonal change preserves \(G_q\). Given any two triples of rectangle corners, such a composite sends the first cubic monomial to a nonzero scalar multiple of the second. Fix one cell variable \(x\). Choose a matching row that does not contain this cell and let \(M\) be its row product. The classes of \(M\) and \(Q\) coincide in \(S/I\). The product \(xM\) contains three corners of a rectangle, so \(xM=0\) in \(S/I\). Thus \(xQ=0\) for each of the nine cell variables. In particular \(Q^2\in I\). The argument distinguishes both exceptional cases: for \(q=0\), \(Q=i\partial_iG^{(5)}\) in the five-term notation of the introduction; for \(q=-1\), the matching matrix with rows \((1,1,1)\), \((1,1,1)\) and \((-1,-1,1)\) makes all nine derivatives zero but has \(Q=1\).

\paragraph{Why there is nothing else.}
Appendix~\ref{finite} gives a square-free monomial initial ideal for every incomplete support and for \(I+(Q)\) at full nonexceptional support. Indeed, if \(g\) is a nonzero normal form, its leading monomial is outside the initial ideal. Square-freeness keeps every power of that monomial outside as well, so no power of \(g\) belongs to the ideal. This proves the affine assertion for incomplete support. At full support with \(q\ne-1\), \(I+(Q)\) is radical and \(Q^2\in I\); thus it is exactly \(\sqrt{I}\). The preceding two paragraphs identify \(\sqrt{I}/I\) with one copy of \(\CC\) in degree three. The remaining full-support case \(q=-1\) is the determinant case from Section~1, with prime Jacobian ideal.

The radical in each case is the intersection of the homogeneous component primes in Section~\ref{supports}, hence is saturated at \(\mathfrak m\). At full support with \(q\ne-1\), multiplication by \(\mathfrak m\) kills its quotient by \(I\), so it is also the saturation of \(I\). More precisely,
\[
                    \copyas{00490020003D0020007300710072007400280049002900200069006E00740065007200730065006300740020002800490020002B0020006D005E00340029002E}{I=\sqrt{I}\ \cap\ (I+\mathfrak m^4).}
\]
In \(S/I\), the image \(\sqrt{I}/I\) is concentrated in degree three, while \((I+\mathfrak m^4)/I\) has only degrees at least four. Their intersection is zero. The ideal \(I+\mathfrak m^4\) is \(\mathfrak m\)-primary: the quotient is Artinian local, with nilpotent maximal ideal \(\mathfrak m/(I+\mathfrak m^4)\). Neither factor alone gives \(I\): the radical contains \(Q\), and the primary factor has support only at the vertex. This is how projectivization discards the embedded component at the vertex.

\section{From surfaces to section duals}
Write \(Y=V(G)\cap T\) as in Theorem~\ref{surfaces}. Each plane contributes one point, each quadric two. We verify first that these are nodes, then that each removes two from the degree of the dual.

\paragraph{Why the singular points of the section are nodes.}
Away from the vertex and the intersections of components, the affine Jacobian scheme is smooth of dimension three. Its tangent space is the kernel of the matrix of derivatives of its nine equations, namely the Hessian of \(G\). The affine Hessian has a three-dimensional kernel and rank six. Quotienting the kernel by the radial line gives the two-dimensional projective tangent space of the surface. The quadratic term is nondegenerate on the six-dimensional projective normal space. A general \(T\) misses the pairwise intersections (dimension at most one) and is transverse to every surface. At each intersection point the tangent space of \(T\) maps isomorphically to that normal space. The restriction of the quadratic term to \(T\) therefore has rank six, so the point is an ordinary double point of \(Y\). Bertini applied on the smooth locus of \(V(G)\) excludes any further singularities. The node count is \(N=27-k\) when one parity is complete and \(k\le2\). At full support with \(q\ne-1\), it is \(N=24\).

 \paragraph{Degree of the dual.}
The cubic fivefold \(Y\) is integral: two distinct components would meet in positive dimension in \(T\), and that intersection would be singular; a repeated component would be singular throughout. Choose the five polars corresponding to a general line in \(T^\vee\). Away from the nodes they cut out its inverse image by the Gauss map, so their intersection on \(Y\) is proper: the line misses any dual of dimension at most four, and meets a five-dimensional dual only where the Gauss fibers are finite.

At a node the Hessian is nondegenerate in the six local coordinates. The linear parts of the five polars cut out a general line, nonisotropic for the quadratic term. Their common local curve is smooth and \(Y\) has order two on it. Thus each node contributes two to the intersection length. B\'ezout gives \(3\cdot2^5=96\), including scheme multiplicities. Since \(96-2N>0\), the dual is a hypersurface. Laumon's formula, applicable to this integral complex hypersurface with isolated singularities and hypersurface dual, subtracts the Milnor numbers of each node and its general hyperplane section, both one \cite[\S3.3 and Cor.~4.2.1]{Laumon}. Hence the degree in \(T^\vee\) is \(96-2N\).

\section{Equivalence and exact determinantal size}
Here equivalence means an invertible linear change of the nine variables over \(\CC\); a nonzero scalar on a cubic can be absorbed by a common rescaling.

\begin{proposition}[Full-support equivalence]
For \(q,q'\in\CC^*\setminus\{-1\}\), the cubics \(G_q\) and \(G_{q'}\) are equivalent exactly when \(q'\in\{q,q^{-1}\}\).
\end{proposition}
\begin{proof}
In the full nonexceptional case, the six physical planes are intrinsic as the linear components of the singular scheme. Their incidence graph is \(K_{3,3}\); the nine row--column intersections are the coordinate points. An equivalence therefore permutes and rescales these points, with physical row and column permutations and possibly transposition. An odd relabeling on one side exchanges the two parities. Margin normalization proves the converse, giving the invariant \(\{q,q^{-1}\}\). This recovers the full-support equivalence criterion in the setting of Schur matrix functionals \cite[arXiv version, Thm.~1.5]{DSP}.
\end{proof}

The exact determinantal complexity of a polynomial is the least size of a matrix of affine-linear forms having it as determinant.

\begin{proposition}[Exact size, all supports]
A nonzero weighted matching cubic has exact determinantal complexity three if \(U+V=0\), and seven otherwise.
\end{proposition}
\begin{proof}
For the first assertion the signed weights \(\operatorname{sgn}(\sigma)\lambda_\sigma\) have equal parity products. At full support we can realize them as margins by Section~1, producing \(\det((a_{ij}x_{ij}))\). If \(U=V=0\), at least one coefficient in each parity is zero; this includes the one-term case. Thus both sides of the matching grid contain an inactive term. Put zero on every edge between two inactive vertices, and one on the other edges. For each active vertex, adjust one edge to an inactive vertex on the other side to give the required signed weight. No such adjustment affects another active vertex. The construction gives the representation even at these degenerate supports. Degree gives the lower bound three. The signed margin equation is the cubic relation of the Birkhoff polytope \cite[arXiv version, \S1.3]{HP}; its ideal-theoretic form is recalled in the appendix.

If \(U+V\ne0\), at least one parity is complete. Theorem~\ref{surfaces} then gives affine singular codimension six. The cubic has degree greater than two and this codimension is at least five, so the bound of Alper--Bogart--Velasco applies and gives exact size at least seven \cite[arXiv version, Thm.~1.2]{ABV}. For the upper bound, weight the middle edges of Grenet's construction \cite[pp.~2--3]{Grenet}. Let \(u_i=x_{1i}\) and \(v_k=x_{3k}\). Put \(M_{ii}=0\) and set \(M_{ik}=\lambda_{(i,j,k)}x_{2j}\) for distinct \(i,j,k\). A scalar Schur complement gives
\[
 \det\begin{pmatrix}0&-u^{\mathsf T}&0\\0&I_3&-M\\v&0&I_3\end{pmatrix}
 =u^{\mathsf T}Mv=G.\qedhere
\]
\end{proof}
The proposition concerns exact representations, not limits of determinants.

\paragraph{Assistance disclosure.}
OpenAI's ChatGPT assisted with proof exploration and review, including checks of the degree-three class at the vertex in Section~\ref{vertex}. Anthropic's Claude suggested extending the radicality check to the five supports with neither parity complete; the resulting component descriptions and exact checks are in Section~\ref{supports} and Appendix~\ref{finite}. ChatGPT also helped prepare and run the Appendix~\ref{finite} scripts, check references, and revise the exposition. OpenAI's Codex audited an earlier draft, flagged the need for the field hypothesis in the binomial-radical statement in Section~1, and reran the Appendix~\ref{finite} scripts. The scripts and instructions in \texttt{anc/} let readers reproduce the indicated membership, Gr\"obner basis, and component-intersection computations. The author is responsible for the contents of the article.

\appendix
\section{Reproducible ideal certificates}\label{finite}
We give the data certifying the radicality step in Section~\ref{vertex}. The variables in this appendix are in the matching grid. Use lexicographic order \(a>b>\cdots>i\). Start with the derivatives in variable order \(a,b,\ldots,i\), each divided by its leading coefficient. For the incomplete cases with a complete parity, take all grid rows and the first \(k\) grid columns active, as in Section~\ref{supports}. In the full case use \(G_q\). Append the following monomials from left to right.
\begin{center}\small
\begin{tabular}{cl}
\toprule
case&additional monomials\\\midrule
\(k=0\)&none\\
\(k=1\)&\texttt{cef bef chi bhi fhi ehi efi efh}\\
\(k=2\)&\texttt{cef fgi cdf fhi chi dfi ehi cgi efi dgi efh dfg}\\
full&\texttt{ghi egh fgi dgh fhi dgi ehi deh dfi def deg efi dfg efh}\\
\bottomrule
\end{tabular}
\end{center}

\paragraph{Membership.}
In a fixed total degree use the graph whose vertices are monomials. A binomial derivative \(m-\epsilon q^j n\) identifies \(hm\) with \(\epsilon q^jhn\) for each monomial \(h\) of complementary degree. Record the inverse multiplier when traversing an edge backwards. A vertex divisible by a monomial derivative gives zero throughout its connected component. Each additional word in the incomplete rows reaches such a vertex. For example at \(k=1\), \(cef=-acg\) by the derivative in \(d\), and \(ac\) is the derivative in \(b\). At full support with \(q\ne-1\), we adjoin \(ghi=Q\), and \(def=Q\) modulo \(I\). The other twelve words vanish by the three-corner argument. The lists therefore generate exactly \(I\) in the first three cases and \(I+(Q)\) in the last.

\paragraph{Leading terms and specialization.}
For each unordered pair of distinct list entries, take the least common multiple of its leading monomials. Reduce the two one-step descendants until neither can be reduced. At each step use the first list entry whose leading monomial divides the current monomial, keeping the sign and exponent of \(q\). In a fixed degree, a sorted letter word which is earlier alphabetically is \emph{larger} for the chosen monomial order. The terminal states agree for all \(36,136,210,253\) pairs, respectively. These are Buchberger's S-pair tests. The corresponding list sizes are \(9,17,21,23\). Every leading word uses each variable at most once. The divisions are monic over \(\CC[q,q^{-1}]\) and therefore specialize at every \(q\ne0\). Identifying the resulting list ideal with \(I+(Q)\) uses, in addition, \(q\ne-1\) in the three-corner membership argument. Thus both steps apply at all nonexceptional full-support parameters, including the allowed roots of unity.

The source archive includes reproduction scripts and run instructions in \texttt{anc/}. The file \texttt{ideaux.py} implements the finite graph and divisions using integer exponents and signs. It also checks the nine products \(xQ\) directly. An independent reconstruction from the nine derivatives in \texttt{r1\_independant.py} uses polynomial arithmetic over \(\QQ(q)\) and checks exceptional specializations separately. The rational-function-field computation checks the lists; the preceding monic divisions justify their use at every allowed parameter.

\paragraph{The five supports with both parities incomplete.}
Use the first \(r\) grid rows and first \(k\) grid columns. Omit zero derivatives, divide by the leading coefficients and order derivatives by the corresponding grid variable. The additional polynomials for the Gröbner bases are:
\[
\begin{array}{c|l|r}
(r,k)&\text{additional basis polynomials}&\text{basis size}\\ \hline
(1,0),(1,1),(2,0)&\text{none}&3,5,6\\
(2,1)&bef,\;cef&9\\
(2,2)&d(cf-gh),\;e(cf-gh)&10
\end{array}
\]
For \((2,1)\), the additions are \(b(ef+ag)-g(ab)\) and \(c(ef+ag)-g(ac)\). For \((2,2)\), they are \(c(df+bh)-h(bc+dg)\) and \(c(ef+ag)-g(ac+eh)\). The script \texttt{incomplete.py} computes the reduced bases over \(\QQ\) and checks that every leading monomial is square-free. It also checks the component ideals in Section~\ref{supports}: compute intersections by eliminating \(s\) from \(sA+(1-s)B\) for each pair of ideals \(A,B\). Evaluation at \(s=0,1\) proves one inclusion; \(p=sp+(1-s)p\) proves the other when \(p\in A\cap B\). The reduced basis of the intersection equals that of the partials, and no component ideal contains another. All these exact basis identities remain valid over \(\CC\).

From the source archive, with SymPy installed for the last two scripts, run:
\begin{verbatim}
python3 -B anc/ideaux.py
python3 -B anc/r1_independant.py
python3 -B anc/incomplete.py
\end{verbatim}

\paragraph{The signed margin equation.}
For completeness, the vanishing ideal of the coefficient image of the diagonally weighted determinant is \((U+V)\). In signed coordinates the margin map sends a monomial in the six weights with exponent vector \((r_i,c_j)\) to the cell monomial with exponents \(r_i+c_j\). Equal images have exponent vectors differing by a multiple of \((1,1,1,-1,-1,-1)\). Grouping terms with the same image shows that the kernel is generated by the difference of the two signed parity products. Undoing the signs yields \(U+V\). The realization on zero margins in the main text accounts for the entire image, including its boundary.

\end{document}